\documentclass[a4paper,11pt,reqno]{amsart}
\usepackage{amssymb}
\usepackage[margin=25mm]{geometry}
\usepackage{xcolor}
\usepackage{graphicx}
\usepackage{booktabs}
\usepackage{placeins}
\usepackage{needspace}
\usepackage[shortlabels]{enumitem}

\newcommand{\R}{\mathbb{R}}
\newcommand{\EE}{\mathbb E}
\newcommand{\prob}{\mathbb P}

\newcommand{\dto}{\xrightarrow{d}}
\newcommand{\Lpto}{\xrightarrow{L^p}}
\newcommand{\ND}{\mathcal N}
\newcommand{\vect}{\mathbf}

\numberwithin{equation}{section}
\allowdisplaybreaks

\newtheorem{theorem}{Theorem}[section]
\newtheorem{lemma}[theorem]{Lemma}

\newtheorem{corollary}[theorem]{Corollary}

\theoremstyle{remark}
\newtheorem{remark}[theorem]{Remark}

\begin{document}

\title[Drift estimation in the CKLS model]{Asymptotic normality and moment convergence of drift estimators in the CKLS model}

\author{Andriy Poberezhets}
\address[A. Poberezhets]{Department of Probability Theory, Statistics and Actuarial Mathematics, Taras Shevchenko National University of Kyiv, Kyiv, Ukraine}
\email{poberezhets\_andriy@knu.ua}

\author{Kostiantyn Ralchenko}
\address[K. Ralchenko]{Department of Probability Theory, Statistics and Actuarial Mathematics, Taras Shevchenko National University of Kyiv, Kyiv, Ukraine}
\email{kostiantynralchenko@knu.ua}
\address[K. Ralchenko]{School of Technology and Innovations, University of Vaasa, Vaasa, Finland}
\thanks{Kostiantyn Ralchenko acknowledges support from the
Research Council of Finland (decision no.~367468).}


\begin{abstract}
We study explicit moment estimators of the two drift parameters of the CKLS
diffusion from continuous observations over a time horizon $T$. We assume that
the volatility scale and the elasticity exponent $\beta\in[1/2,1)$ are known.
We establish joint asymptotic normality and show that the estimators have
finite absolute moments of every positive order at each finite horizon.
The absolute moments of the normalized estimation errors converge to the
corresponding Gaussian moments, yielding the exact $L^p$ convergence rate
$T^{-1/2}$ for every positive order~$p$. We also construct joint confidence
regions using a consistent estimator of the asymptotic covariance matrix.
The results include the Cox--Ingersoll--Ross model for all positive parameter
values, even when the process can reach zero.
\end{abstract}

\maketitle

\section{Introduction}
The Chan--Karolyi--Longstaff--Sanders (CKLS) model \cite{chan1992}
describes short-term interest rates by a mean-reverting diffusion
whose diffusion coefficient is proportional to a power of the current
state. When the exponent is $1/2$, the model reduces to the
Cox--Ingersoll--Ross (CIR) process~\cite{cox1985}. These diffusions
also arise in stochastic volatility models. In Heston's model
\cite{heston1993}, the instantaneous variance follows a CIR process.
For example, in Gatheral's double constant elasticity of variance (CEV) model \cite{gatheral},
the instantaneous variance reverts to a stochastic level that itself
follows a CKLS diffusion.

More precisely, we consider the mean-reverting CEV diffusion $r = \{r_t,\ t\ge0\}$ satisfying the
stochastic differential equation
\begin{equation}\label{eq:ckls-sde}
dr_t=(a-br_t)\,dt+\sigma r_t^\beta\,dW_t,
\end{equation}
where $W = \{W_t,\ t\ge0\}$ is a standard Wiener process. Throughout the paper, we assume
that $a,b,\sigma>0$, that $\beta\in[1/2,1)$, and that the initial value
$r_0>0$ is deterministic. Under these assumptions, equation~\eqref{eq:ckls-sde}
has a unique nonnegative strong solution \cite[Prop.~2.1 and the discussion following it]{andersen2007}.

Our objective is to estimate the drift
parameters $a$ and $b$ from continuous observations of $r$ on the interval $[0,T]$.
We treat the diffusion parameters $\sigma$ and $\beta$ as known. This
assumption is natural under continuous observation because both parameters
can be identified from the quadratic variation of the observed path
without knowledge of $a$ or $b$ \cite[Sect.~5]{mishura2022}. A related
pathwise method, developed in \cite{dokuchaev2017}, uses an auxiliary complex-valued process to estimate
$\sigma$ and $\beta$. For high-frequency discrete
observations, Ning and Shimizu \cite{ningElasticity} constructed an estimator
of the CKLS elasticity parameter and studied its asymptotic distribution.

The general theory of parameter estimation for time-homogeneous diffusions
is developed in \cite{Bishwal,Iacus,Kutoyants,Liptser-stat2}.
The CKLS diffusion coefficient $x\mapsto\sigma x^\beta$ vanishes at zero
and fails to be Lipschitz continuous near zero.
Therefore, general estimation results
that require either a positive lower bound on the diffusion coefficient or
Lipschitz continuity cannot be applied directly. For the CKLS model with $\beta\in(1/2,1)$, strong consistency and asymptotic normality of the maximum likelihood estimators of the drift parameters were established in \cite{mishura2022}. Recently, Mazzonetto and Nieto \cite{mazzonettoNieto} studied likelihood and quasi-likelihood estimation of the drift parameters in a threshold CKLS model under continuous and discrete observation.

For the CIR model ($\beta=1/2$), drift estimation from discrete
observations has been studied under various sampling schemes
\cite{DeRossi2010,Kladivko2007,OverbeckRyden1997}. For continuous
observations, Ben Alaya and Kebaier \cite{benalaya2012,benalaya2013}
studied the asymptotic behavior of maximum likelihood estimators in
both ergodic and nonergodic regimes. The usual formula for the joint
estimator of $a$ and $b$ involves $\int_0^T r_t^{-1}\,dt$.
When the Feller condition $2a\ge\sigma^2$ holds, the process remains strictly positive and this
integral is finite almost surely for every finite $T$. When
$2a<\sigma^2$, the process can reach zero, and the integral diverges
at the first hitting time. Since $a$ is unknown, it is not known in advance
whether the strict positivity condition holds.

The CIR moment estimators introduced in \cite{dehtiar2022} avoid the integral
of $r_t^{-1}$. Their explicit formulas follow from identities for the first two
moments of the invariant distribution and involve only nonnegative powers of
the observed process. These estimators are well defined and strongly consistent
for all $a,b,\sigma>0$.
Their joint asymptotic normality under continuous observation was subsequently
established in \cite{prykhodko2025}, which also treated their discretization.
For $\beta\in(1/2,1)$, the extension of this construction and a proof of strong
consistency are given in \cite{mishura2022}.

In this paper, we establish joint asymptotic normality of the moment-based
estimators introduced in \cite{mishura2022} for $\beta\in(1/2,1)$, extending
the known CIR result. Both estimators are ratios with a common denominator.
To control their moments, we show that, for every $\beta\in[1/2,1)$,
this denominator has finite inverse moments of every positive order at each
$T>0$, with uniform bounds for $T\ge1$.
These bounds yield finiteness of all positive absolute moments of the
estimators. We further show that the absolute moments of the normalized
estimation errors converge to those of their respective Gaussian limits,
giving the exact $L^p$ convergence rate $T^{-1/2}$ for every $p>0$.
We also construct a consistent estimator of the asymptotic covariance
matrix and use it to obtain joint confidence regions for $(a,b)$.

The remainder of the paper is organized as follows.
Section~\ref{sec:main-results} introduces the estimators and states their
asymptotic properties. In Section~\ref{sec:simulations}, we examine estimation accuracy, moment convergence, and confidence-region coverage in simulations.
The proofs are given in Section~\ref{sec:proofs}.

\section{Drift estimators and main results}\label{sec:main-results}

We consider the moment estimators introduced in \cite[Sect.~4]{mishura2022}
for $\beta\in(1/2,1)$ and in \cite{dehtiar2022} for $\beta=1/2$.
Given a continuous observation of $r$ on $[0,T]$, these estimators are
\begin{equation}\label{eq:estimators}
\tilde a_T=\frac{\sigma^2(1-\beta)m_1(T)^2}{D_T},
\qquad
\tilde b_T=\frac{\sigma^2(1-\beta)m_1(T)}{D_T},
\end{equation}
where
\begin{gather}
m_\alpha(T):=\frac1T\int_0^T r_t^\alpha\,dt,\qquad \alpha\ge0,
\label{eq:empirical-moments}\\
D_T:=m_{3-2\beta}(T)-m_1(T)m_{2-2\beta}(T).
\label{eq:DT-definition}
\end{gather}
Almost surely, $D_T>0$ for every $T>0$,
even when the process can reach
zero (see Remark~\ref{rem:positive-denominator} below). Both estimators are strongly
consistent, as proved in \cite[Theorem~4.3]{mishura2022} for
$\beta\in(1/2,1)$ and in \cite{dehtiar2022} for $\beta=1/2$.
Formula~\eqref{eq:estimators} also gives
$\tilde a_T/\tilde b_T=m_1(T)$.
Thus the estimator of the long-run mean $a/b$ is the time average of the observed process.

The invariant moments of $r$ determine the covariance matrix in the joint Gaussian limit.
The process $r$ has a unique invariant distribution with density
$p_\infty$ on $(0,\infty)$ and no atom at zero
\cite[Prop.~2.2]{andersen2007}. For $\beta\in(1/2,1)$, the density is
\begin{equation}\label{eq:ckls-density}
p_\infty(x)=C x^{-2\beta}\exp\!\left\{
-\frac{2}{\sigma^2}\left(
\frac{a}{(2\beta-1)x^{2\beta-1}}
+\frac{b x^{2-2\beta}}{2-2\beta}\right)\right\},\qquad x>0,
\end{equation}
where $C$ normalizes the integral to one. For $\beta=1/2$, the invariant
distribution is Gamma with shape $2a/\sigma^2$ and rate $2b/\sigma^2$.
Its density is
\[
p_\infty(x)=\frac{(2b/\sigma^2)^{2a/\sigma^2}}{\Gamma(2a/\sigma^2)}
x^{2a/\sigma^2-1}e^{-2bx/\sigma^2},\qquad x>0.
\]
We write $\mu_\alpha=\int_0^\infty x^\alpha p_\infty(x)\,dx$ for the
invariant moment of order $\alpha$. For $\beta\in(1/2,1)$, this moment is
finite for every $\alpha\in\R$ \cite[Sect.~2]{mishura2022}.
For $\beta=1/2$, the Gamma density shows that $\mu_\alpha$ is finite precisely
when $\alpha>-2a/\sigma^2$,
in which case
\begin{equation}\label{eq:cir-moments}
\mu_\alpha=
\left(\frac{\sigma^2}{2b}\right)^\alpha
\frac{\Gamma(2a/\sigma^2+\alpha)}{\Gamma(2a/\sigma^2)}.
\end{equation}

We can now state the joint asymptotic normality result.

\begin{theorem}\label{thm:asymptotic-normality}
As $T\to\infty$,
\[
\sqrt{T}
\begin{pmatrix}
\tilde a_T-a\\[2pt]
\tilde b_T-b
\end{pmatrix}
\dto
\ND(\vect0,\Sigma),
\]
where the positive definite covariance matrix $\Sigma$ is given by
\begin{equation}\label{eq:Sigma}
\Sigma=
\frac{b^4}{a^2\sigma^2(1-\beta)^2}\, A \Gamma A^{\top},
\end{equation}
with
\begin{equation}\label{eq:Gamma}
A=
\begin{pmatrix}
\mu_{3-2\beta} & \frac{a}{b}
\\
\mu_{2-2\beta}
& 1
\end{pmatrix},
\qquad
\Gamma
=
\begin{pmatrix}
\mu_{2\beta}
&
-\mu_2
\\
-\mu_2
&
\mu_{4-2\beta}
\end{pmatrix}.
\end{equation}
\end{theorem}

\begin{remark}
For $\beta=1/2$, substitution of \eqref{eq:cir-moments} into \eqref{eq:Sigma} gives
\begin{equation}\label{eq:Sigma-CIR}
\Sigma_{\mathrm{CIR}}=
\begin{pmatrix}
\dfrac{a(2a+\sigma^2)}b&2a+\sigma^2\\[1ex]
2a+\sigma^2&\dfrac{2b(a+\sigma^2)}a
\end{pmatrix},
\end{equation}
in agreement with \cite[Theorem~2.2]{prykhodko2025}.
\end{remark}

We next turn to the finite-horizon moments of the estimators and the rate at which their errors decay.

\begin{theorem}\label{thm:Lp-convergence}
For every $p>0$ and $T>0$,
\[
\EE|\tilde a_T|^p+\EE|\tilde b_T|^p<\infty.
\]
Moreover, for every $p>0$, there exists a constant
$C_p>0$ such that
\[
\EE|\tilde a_T-a|^p
+\EE|\tilde b_T-b|^p
\le C_pT^{-p/2},
\qquad T\ge1.
\]
\end{theorem}

Theorems~\ref{thm:asymptotic-normality} and~\ref{thm:Lp-convergence} also yield
convergence of the moments of the normalized estimation errors.
Write $\theta=(a,b)^\top$ and $\tilde\theta_T=(\tilde a_T,\tilde b_T)^\top$.

\begin{corollary}\label{cor:moment-convergence}
Let $Z\sim\ND(\vect0,\Sigma)$, where $\Sigma$ is given by
\eqref{eq:Sigma}. For every $p>0$, as $T\to\infty$,
\begin{equation}\label{eq:normalized-moment-limit}
\begin{aligned}
T^{p/2}\EE|\tilde a_T-a|^p&\to\EE|Z_1|^p\in(0,\infty),\\
T^{p/2}\EE|\tilde b_T-b|^p&\to\EE|Z_2|^p\in(0,\infty).
\end{aligned}
\end{equation}
Moreover, as $T\to\infty$,
\begin{equation}\label{eq:bias-covariance-limits}
\sqrt T\bigl(\EE\tilde\theta_T-\theta\bigr)
\to\vect0,
\qquad
T\operatorname{Cov}(\tilde\theta_T)\to\Sigma.
\end{equation}
\end{corollary}

Thus, for every $p>0$, each estimator converges in $L^p$ to its drift parameter
at the exact rate $T^{-1/2}$. In particular, the mean squared errors of
$\tilde a_T$ and $\tilde b_T$ are asymptotic to $\Sigma_{11}/T$ and
$\Sigma_{22}/T$, respectively.

To estimate $\Sigma$, we replace $a$ and $b$ in
\eqref{eq:Sigma}--\eqref{eq:Gamma} by their moment estimators and each
invariant moment $\mu_\alpha$ by its empirical counterpart $m_\alpha(T)$.
This gives the empirical matrices
\begin{equation}\label{eq:empirical-covariance-components}
\widehat{A}_T=
\begin{pmatrix}
m_{3-2\beta}(T)&m_1(T)\\
m_{2-2\beta}(T)&1
\end{pmatrix},
\qquad
\widehat\Gamma_T=
\begin{pmatrix}
m_{2\beta}(T)&-m_2(T)\\
-m_2(T)&m_{4-2\beta}(T)
\end{pmatrix},
\end{equation}
and the covariance estimator
\begin{equation}\label{eq:Sigma-hat}
\widehat\Sigma_T
=\frac{\sigma^2}{D_T^2}\widehat{A}_T\widehat\Gamma_T\widehat{A}_T^\top.
\end{equation}

The covariance estimator can therefore be computed directly from the
observed path without evaluating the invariant density.

\begin{corollary}\label{cor:studentization}
Almost surely, $\widehat\Sigma_T$ is positive definite for every
$T>0$, and
\[
\widehat\Sigma_T\to\Sigma
\qquad\text{a.s. as }T\to\infty.
\]
Furthermore,
\begin{equation}\label{eq:studentized-limit}
\sqrt T\,\widehat\Sigma_T^{-1/2}
(\tilde\theta_T-\theta)
\dto\ND(\vect0,I_2)\qquad\text{as }T\to\infty,
\end{equation}
where $I_2$ denotes the $2\times2$ identity matrix and
$\widehat\Sigma_T^{-1/2}$ is the symmetric positive definite
inverse square root. Consequently,
\begin{equation}\label{eq:wald-limit}
T(\tilde\theta_T-\theta)^\top\widehat\Sigma_T^{-1}
(\tilde\theta_T-\theta)\dto\chi_2^2\qquad\text{as }T\to\infty.
\end{equation}
\end{corollary}

\begin{remark}\label{rem:confidence-region}
For $\eta\in(0,1)$, a joint confidence region for $(a,b)$ with asymptotic coverage $\eta$ is
\[
\mathcal C_{T,\eta}
=\left\{\vartheta\in(0,\infty)^2:
T(\tilde\theta_T-\vartheta)^\top\widehat\Sigma_T^{-1}
(\tilde\theta_T-\vartheta)
\le\chi^2_{2,\eta}\right\},
\]
where $\chi^2_{2,\eta}$ is the $\eta$-quantile
of the $\chi_2^2$ distribution.
\end{remark}

\section{Simulations}\label{sec:simulations}
\raggedbottom

We use simulation experiments to examine how the estimation errors decrease with the observation horizon,
how well the joint Gaussian limit describes the normalized errors and their moments, and how
often the joint confidence region contains the true drift parameters.

\subsection{Simulation design}\label{subsec:sim-design}
All simulations use $b=2$ and $r_0=1$, with $\sigma$ and $\beta$ known.
For the CKLS model with $a=1$, we consider $\beta\in\{0.55,0.70,0.90\}$
at $\sigma=0.5$.
For the CIR model ($\beta=1/2$), we set $\sigma=1$ and take
$a\in\{0.25,0.5,1\}$. The corresponding Feller ratios $2a/\sigma^2$
are $0.5$, $1$, and $2$, respectively, covering values below, at, and
above the threshold. For each parameter setting in the main experiment,
we simulate $N=10{,}000$ independent paths and report results for
$T=20,100,1000$.

Let $R_k$ denote the simulated value at time $k\Delta$.
The main experiment uses the time step $\Delta=10^{-3}$.
For $\beta\in(1/2,1)$, Euler approximations can take negative values;
see \cite{halidias2015} for positivity-preserving methods for
mean-reverting CEV diffusions. Therefore, we use the explicit Euler update
projected onto $[\varepsilon,\infty)$:
\[
R_{k+1}=\max\bigl\{R_k+(a-bR_k)\Delta
 +\sigma R_k^\beta\sqrt\Delta\,Z_k,\,\varepsilon\bigr\},
\qquad \varepsilon=10^{-8},
\]
where the $Z_k$ are independent standard normal variables.

For $\beta=1/2$, we sample the grid values from the exact noncentral
chi-square transition distribution \cite{alfonsi2015}, including when
zero is attainable. For both models, we approximate the empirical moments
by the left-endpoint sum
\[
m_\alpha(T)\approx\frac{\Delta}{T}\sum_{k=0}^{T/\Delta-1}R_k^\alpha,
\qquad
\alpha\in\{1,2-2\beta,3-2\beta,2\beta,2,4-2\beta\}.
\]
Subsection~\ref{subsec:sim-sensitivity} examines how the results change when the grid is refined.

To compute the theoretical covariance matrix $\Sigma$ in \eqref{eq:Sigma}
for $\beta\in(1/2,1)$, we evaluate the invariant moments by numerical
integration against the density \eqref{eq:ckls-density}, using $x=e^y$.
For the CIR model, we use the explicit formulas \eqref{eq:cir-moments}
and \eqref{eq:Sigma-CIR}.

\subsection{Estimation accuracy and joint coverage}\label{subsec:sim-accuracy}
We write $B_a$ and $B_b$ for the empirical biases, computed as the mean
estimation error (estimate minus true value) across the $N$ paths.
The root mean square error (RMSE) is the square root of the mean squared error.
Tables~\ref{tab:sim-baseline} and~\ref{tab:sim-cir} report both measures
at $T=20,100,1000$, together with the empirical coverage of the nominal
$95\%$ joint confidence regions. The oracle region uses the theoretical
covariance matrix $\Sigma$, and the feasible region of Remark~\ref{rem:confidence-region} uses its pathwise estimate
$\widehat\Sigma_T$. With $N=10000$ independent replications,
coverage near $95\%$ has a Monte Carlo standard error of about $0.22$
percentage points.

\begin{table}[!htbp]
\centering\small
\caption{Estimation accuracy and joint coverage for the CKLS model ($a=1$, $b=2$, $\sigma=0.5$, $r_0=1$).}
\label{tab:sim-baseline}
\begin{tabular}{rr rrrr rr}
\toprule
$\beta$ & $T$ & $B_a$ & $\mathrm{RMSE}_a$ & $B_b$ & $\mathrm{RMSE}_b$ & Oracle (\%) & Feasible (\%)\\
\midrule
0.55 & 20 & 0.0394 & 0.2300 & 0.0347 & 0.4541 & 93.56 & 95.98\\
0.55 & 100 & 0.0078 & 0.1051 & 0.0066 & 0.2210 & 94.52 & 95.18\\
0.55 & 1000 & 0.0002 & 0.0336 & $-0.0007$ & 0.0713 & 94.68 & 94.70\\
\addlinespace
0.70 & 20 & 0.0190 & 0.2222 & $-0.0015$ & 0.4516 & 94.41 & 96.19\\
0.70 & 100 & 0.0033 & 0.1051 & $-0.0004$ & 0.2232 & 95.15 & 95.40\\
0.70 & 1000 & 0.0000 & 0.0336 & $-0.0004$ & 0.0721 & 95.26 & 95.09\\
\addlinespace
0.90 & 20 & 0.0005 & 0.2194 & $-0.0404$ & 0.4523 & 94.54 & 95.97\\
0.90 & 100 & $-0.0009$ & 0.1060 & $-0.0099$ & 0.2273 & 95.34 & 95.76\\
0.90 & 1000 & $-0.0012$ & 0.0350 & $-0.0032$ & 0.0754 & 95.08 & 94.94\\
\addlinespace
\bottomrule
\end{tabular}
\end{table}

For the configurations in Table~\ref{tab:sim-baseline}, the RMSE of both
estimators changes little with $\beta$ but decreases substantially as the
observation horizon grows. Increasing $T$ from $100$ to $1000$ reduces
each RMSE by about a factor of three, close to the factor $\sqrt{10}$
predicted by Corollary~\ref{cor:moment-convergence}. Even at $T=20$,
squared bias accounts for less than $3\%$ of the mean squared error for
either estimator, so most of the error comes from variation across paths.
At $T=1000$, all six empirical RMSEs are within $2\%$ of their
asymptotic benchmarks $\sqrt{\Sigma_{jj}/T}$, with $j=1$ for $a$ and
$j=2$ for $b$.

\begin{table}[!htbp]
\centering\small
\caption{Estimation accuracy and joint coverage for the CIR model ($b=2$, $\sigma=1$, $\beta=1/2$, $r_0=1$).}
\label{tab:sim-cir}
\begin{tabular}{rr rrrr rr}
\toprule
$a$ & $T$ & $B_a$ & $\mathrm{RMSE}_a$ & $B_b$ & $\mathrm{RMSE}_b$ & Oracle (\%) & Feasible (\%)\\
\midrule
0.25 & 20 & 0.0234 & 0.0778 & $-0.0461$ & 0.5867 & 95.22 & 96.76\\
0.25 & 100 & 0.0062 & 0.0376 & 0.0126 & 0.3815 & 96.16 & 96.51\\
0.25 & 1000 & 0.0008 & 0.0133 & 0.0030 & 0.1399 & 95.04 & 95.15\\
\addlinespace
0.50 & 20 & 0.0610 & 0.1502 & 0.1514 & 0.6134 & 93.05 & 96.04\\
0.50 & 100 & 0.0147 & 0.0671 & 0.0471 & 0.3254 & 94.89 & 95.51\\
0.50 & 1000 & 0.0016 & 0.0223 & 0.0054 & 0.1095 & 94.93 & 95.12\\
\addlinespace
1.00 & 20 & 0.1426 & 0.3003 & 0.2753 & 0.6483 & 89.97 & 94.71\\
1.00 & 100 & 0.0315 & 0.1232 & 0.0642 & 0.2822 & 93.87 & 94.93\\
1.00 & 1000 & 0.0030 & 0.0387 & 0.0054 & 0.0886 & 94.99 & 95.12\\
\addlinespace
\bottomrule
\end{tabular}
\end{table}

For the CIR model, \eqref{eq:Sigma-CIR} predicts that increasing $a$
at fixed $b$ and $\sigma$ increases the absolute RMSE of $\tilde a_T$
and decreases that of $\tilde b_T$ at long horizons.
Table~\ref{tab:sim-cir} shows both patterns at $T=1000$.
Although the absolute RMSE of $\tilde a_T$ increases, its RMSE relative
to the true value of $a$ falls from $5.3\%$ to $3.9\%$.
For $\tilde b_T$, the RMSE increases with $a$ at $T=20$ and decreases
with $a$ at $T=1000$, as the asymptotic covariance formula predicts for long horizons.

At $T=1000$, the empirical RMSEs in both tables are close to the values
predicted by the diagonal entries of $\Sigma$. At this horizon, estimating
$\Sigma$ also has little effect on joint coverage: both the oracle and
feasible regions cover the true parameter pair in approximately $95\%$
of replications. The difference can be appreciable at shorter horizons.
For example, in the CIR model with $a=1$ and $T=20$, coverage is
$90.0\%$ for the oracle region and $94.7\%$ for the feasible region.

\FloatBarrier

\subsection{Joint asymptotic normality and moment convergence}\label{subsec:sim-moments-inference}
\begin{figure}[!htbp]
\centering
\includegraphics[width=0.96\textwidth]{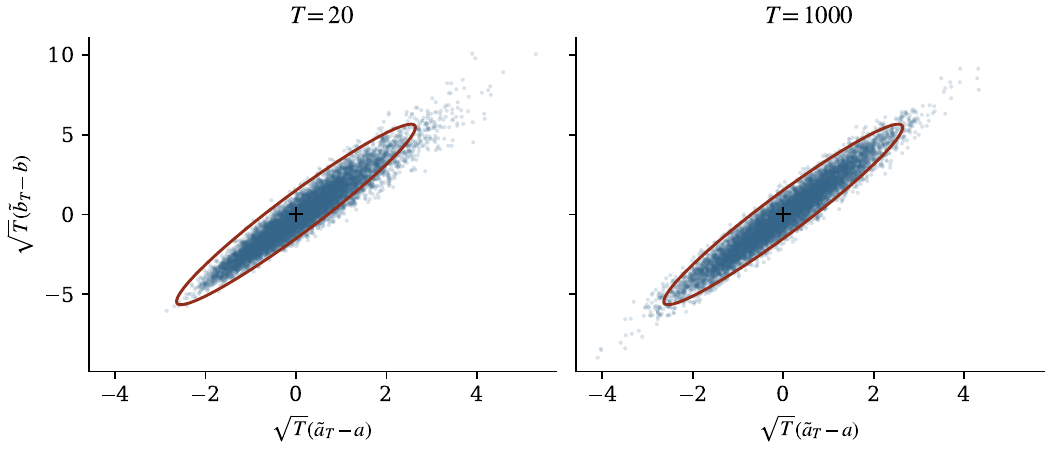}
\caption{Joint normalized drift estimation errors for the CKLS model with
$(a,b,\sigma,\beta)=(1,2,0.5,0.7)$ and $r_0=1$. Each panel shows
$10000$ simulated error pairs. The cross marks the origin and the curve
encloses $95\%$ of the limiting $\ND(\vect0,\Sigma)$ distribution.}
\label{fig:joint-errors}
\end{figure}

Figure~\ref{fig:joint-errors} shows that coverage close to $95\%$ can coexist
with visible skewness. At $T=20$, the Gaussian ellipse from
Theorem~\ref{thm:asymptotic-normality} contains $94.41\%$ of the simulated
error pairs (Table~\ref{tab:sim-baseline}), yet the cloud extends farther into
the upper-right tail. At $T=1000$, the cloud is more nearly symmetric about
the origin. The empirical skewness falls from $0.52$ to $0.05$ for the
normalized error of $\tilde a_T$ and from $0.48$ to $0.07$ for that of
$\tilde b_T$. The empirical covariance
also moves closer to $\Sigma_{12}=2.40$, from $1.91$ to $2.33$.

We next examine the convergence of the marginal error moments in
Corollary~\ref{cor:moment-convergence}. For $p=2$ and $p=4$, we divide the empirical $p$th absolute
moment of each normalized estimation error by the corresponding Gaussian
moment. This gives the ratios
\begin{equation}\label{eq:sim-moment-ratio}
\begin{aligned}
R_{p,a}(T)&=\frac{N^{-1}\sum_{i=1}^N|\sqrt T(\tilde a_T^{(i)}-a)|^p}{\EE|Z_1|^p},\\
R_{p,b}(T)&=\frac{N^{-1}\sum_{i=1}^N|\sqrt T(\tilde b_T^{(i)}-b)|^p}{\EE|Z_2|^p},
\end{aligned}
\end{equation}
where $Z\sim\ND(\vect0,\Sigma)$. The Gaussian moments in the denominators are
$\EE Z_j^2=\Sigma_{jj}$ and $\EE Z_j^4=3\Sigma_{jj}^2$ for $j=1,2$.
A ratio close to one indicates agreement between the empirical and Gaussian moments.
For $p=2$, each ratio compares the empirical RMSE with its asymptotic
benchmark. For example, $R_{2,a}(T)=(\mathrm{RMSE}_a/\sqrt{\Sigma_{11}/T})^2$.
A ratio below one means that the empirical error moment is smaller than
its Gaussian limit. The fourth-moment ratios give greater weight to
large estimation errors.

Table~\ref{tab:sim-moments} compares second and fourth moments
for the CKLS model with $\sigma=0.5$, $\beta=0.7$ and the CIR model below the Feller threshold. The standard error in parentheses estimates how much the reported moment ratio
would vary across repetitions of the simulation with the same grid and number of paths.

\begin{table}[!htbp]
\centering\small
\setlength{\tabcolsep}{5pt}
\caption{Second and fourth error moments relative to their Gaussian limits
($b=2$, $r_0=1$, $N=10000$).}
\label{tab:sim-moments}
\begin{tabular}{r rrrr}
\toprule
$T$ & $R_{2,a}(T)$ & $R_{2,b}(T)$ & $R_{4,a}(T)$ & $R_{4,b}(T)$\\
\midrule
\multicolumn{5}{l}{CKLS: $a=1$, $\sigma=0.5$, $\beta=0.7$}\\
20 & 0.850 (0.014) & 0.762 (0.012) & 0.886 (0.043) & 0.663 (0.033)\\
100 & 0.950 (0.013) & 0.931 (0.013) & 0.903 (0.029) & 0.869 (0.029)\\
1000 & 0.974 (0.014) & 0.970 (0.014) & 0.957 (0.033) & 0.940 (0.033)\\
\addlinespace
\multicolumn{5}{l}{CIR: $a=0.25$, $\sigma=1$, $\beta=1/2$}\\
20 & 0.646 (0.012) & 0.344 (0.005) & 0.587 (0.033) & 0.123 (0.005)\\
100 & 0.754 (0.011) & 0.728 (0.011) & 0.578 (0.019) & 0.557 (0.021)\\
1000 & 0.950 (0.014) & 0.978 (0.014) & 0.947 (0.035) & 0.967 (0.032)\\
\bottomrule
\end{tabular}
\end{table}
\FloatBarrier

At $T=20$, the empirical second and fourth moments are below their Gaussian
benchmarks for both estimators in both configurations. The discrepancy is
particularly pronounced for $\tilde b_T$ in the CIR model below the Feller
threshold. Its second and fourth error moments are about $34\%$ and $12\%$
of their respective benchmarks. At $T=1000$, these proportions reach $98\%$
and $97\%$, respectively. Across both configurations, all eight ratios then
lie between $0.94$ and $0.98$, consistent with the moment convergence in
Corollary~\ref{cor:moment-convergence}.

\subsection{Sensitivity to the time step}\label{subsec:sim-sensitivity}
To assess the effect of the time step, we compare estimates computed on three
grids with $\Delta=10^{-3},\,5\times10^{-4},\,2.5\times10^{-4}$.
We consider the CKLS case $(\sigma,\beta)=(0.5,0.9)$ in Table~\ref{tab:sim-baseline}
and the CIR case $a=0.25$ in Table~\ref{tab:sim-cir}. At each horizon
($T=100$ and $T=1000$), we use $2000$ paired replications so that differences
across grids reflect the effect of refinement on the same realization.
For CKLS, we form each coarse-grid Brownian increment by summing the
corresponding fine-grid increments. For CIR, we subsample the same exact grid
values. Between the
coarsest and finest grids, the largest observed change in feasible coverage
was $0.20$ percentage points (paired Monte Carlo standard error $0.10$
percentage points). The second- and fourth-moment ratios changed by less
than $0.007$ in absolute value.

For the CKLS case at $T=1000$, refining the grid from the coarsest to the
finest step increased the mean estimate of $b$ by $0.00166$, about half
the magnitude of the empirical bias reported in Table~\ref{tab:sim-baseline}.
Thus coverage and moment ratios changed little over the grids examined,
but the choice of time step matters when interpreting biases of a few
thousandths.

\FloatBarrier
\flushbottom

\section{Proofs}\label{sec:proofs}

We first derive a martingale representation of the normalized estimation errors
and use it to prove joint asymptotic normality. We then bound the inverse
moments of the common denominator to obtain the $L^p$ convergence rate and
convergence of error moments. Finally, we justify the joint confidence regions.

In the proofs, $C$, with or without subscripts, denotes a constant that may
change from line to line and is independent of $t$ and $T$ unless otherwise
indicated.

\subsection{Ergodic properties and moment bounds}\label{subsec:proof-ergodic}
By the ergodic theorem \cite[Chap.~I, \S1, Thm.~9]{skorokhod1989}, for every Borel function
$f$ with $\int_0^\infty |f(x)|p_\infty(x)\,dx<\infty$, 
\[
\frac1T\int_0^T f(r_t)\,dt\to\int_0^\infty f(x)p_\infty(x)\,dx
\qquad\text{a.s. as }T\to\infty.
\]
In particular, for every $\alpha\ge0$,
\begin{equation}\label{eq:ergodic-mu}
m_\alpha(T)\to\mu_\alpha
\qquad\text{a.s. as }T\to\infty.
\end{equation}
For $\beta=1/2$, Pap and Szab\'o \cite[Theorem~2.2(iii)]{papSzabo2016}
give the ergodic limit for all $a,b,\sigma>0$, including $2a<\sigma^2$.
For $1/2<\beta<1$, \eqref{eq:ergodic-mu} is given in
\cite[Cor.~2.2]{mishura2022}.
The invariant moments satisfy
\begin{equation}\label{eq:stationary-identities}
\mu_1=\frac ab,
\qquad
b\mu_{3-2\beta}
=a\mu_{2-2\beta}+\sigma^2(1-\beta)\mu_1.
\end{equation}
For $\beta\in(1/2,1)$, these identities were established in the
proofs of Lemmas~4.1--4.2 in \cite{mishura2022}.
For $\beta=1/2$, both identities follow from the moment formula \eqref{eq:cir-moments}.

By \eqref{eq:ergodic-mu} and \eqref{eq:stationary-identities},
\begin{equation}\label{eq:DT-limit}
D_T\to D:=\mu_{3-2\beta}-\mu_1\mu_{2-2\beta}
=\frac{\sigma^2(1-\beta)a}{b^2}>0
\qquad\text{a.s. as }T\to\infty;
\end{equation}
see also \cite[Lemmas~4.1--4.2 and Thm.~4.3]{mishura2022}
for $\beta\in(1/2,1)$ and \cite{dehtiar2022} for $\beta=1/2$.

\begin{remark}\label{rem:positive-denominator}
The estimators $\tilde a_T$ and $\tilde b_T$ are well defined
for every $T>0$ almost surely.
Indeed, the denominator $D_T$ admits the representation
\begin{equation}\label{eq:D-double-integral}
D_T
=
\frac{1}{2T^2}
\int_0^T\!\!\int_0^T
(r_t-r_s)
\bigl(r_t^{2-2\beta}-r_s^{2-2\beta}\bigr)
\,ds\,dt.
\end{equation}
Since $2-2\beta>0$, the integrand is nonnegative
and vanishes only when $r_t=r_s$.
By continuity and $r_0>0$, almost surely there exists
$\eta>0$ such that $r_t\ge r_0/2$ for $0\le t\le\eta$.
On this interval, the quadratic variation satisfies
\[
[r]_v-[r]_u=\sigma^2\int_u^v r_t^{2\beta}\,dt>0,
\qquad 0\le u<v\le\eta.
\]
Thus, every interval $[0,T]$, $T>0$, contains a nontrivial
initial subinterval on which the trajectory is strictly
positive and nonconstant. Consequently, $D_T>0$ for every
$T>0$ almost surely, even if the CIR process subsequently
hits zero. Since $m_1(T)>0$, both estimators are strictly positive.
\end{remark}

To control the integrals that enter the estimation errors, we first bound the moments of $r_t$ uniformly in time.

\begin{lemma}\label{lem:moment-bounds}
For every $\alpha>0$, $\sup_{t\ge0}\EE r_t^\alpha<\infty$.
\end{lemma}

\begin{proof}
It suffices to consider $\alpha\ge2$, since for $0<\alpha<2$ Lyapunov's
inequality gives $\EE r_t^\alpha\le(\EE r_t^2)^{\alpha/2}$ for every $t\ge0$.
For $\beta=1/2$, the claim follows from
\cite[Prop.~3(2)]{benalaya2013}. Suppose $1/2<\beta<1$.
Let $\mathcal L$ be the generator of the CKLS diffusion. For $x>0$,
\begin{equation}\label{eq:generator-power}
\mathcal L(x^\alpha)
=\alpha a x^{\alpha-1}-\alpha b x^\alpha
+\frac{\alpha(\alpha-1)}2\sigma^2x^{\alpha-2+2\beta}.
\end{equation}
For $\alpha\ge2$, the two positive terms have powers strictly less
than $\alpha$. Hence, with $c_\alpha=\alpha b/2$, there is
$K_\alpha>0$ such that
\begin{equation}\label{eq:moment-generator-bound}
\mathcal L(x^\alpha)+c_\alpha x^\alpha\le K_\alpha,
\qquad x>0.
\end{equation}
For sufficiently large integers $n$, set
\[
\tau_n=\inf\{t\ge0:r_t\notin(1/n,n)\}.
\]
For $1/2<\beta<1$, the solution is strictly positive and nonexplosive
\cite[Prop.~2.1]{andersen2007}. Thus continuity implies
$\tau_n\uparrow\infty$ almost surely. Applying It\^o's formula to
$e^{c_\alpha(t\wedge\tau_n)}r_{t\wedge\tau_n}^\alpha$,
taking expectations, and using \eqref{eq:moment-generator-bound} gives
\[
\EE\left[e^{c_\alpha(t\wedge\tau_n)}
r_{t\wedge\tau_n}^\alpha\right]
\le r_0^\alpha+K_\alpha\int_0^t e^{c_\alpha s}\,ds.
\]
The stopped stochastic integral has zero expectation because its
integrand is bounded on each fixed time interval. Fatou's lemma
therefore yields
\[
\EE r_t^\alpha\le r_0^\alpha e^{-c_\alpha t}
+\frac{K_\alpha}{c_\alpha}(1-e^{-c_\alpha t}),\qquad t\ge0,
\]
which proves the uniform bound.
\end{proof}

\begin{remark}
If $1/2<\beta<1$, the conclusion of Lemma~\ref{lem:moment-bounds} holds
for every $\alpha\in\R$. For $\alpha<0$, the term $\alpha a x^{\alpha-1}$
in \eqref{eq:generator-power} dominates as $x\downarrow0$, since $2\beta>1$,
and all terms tend to zero as $x\to\infty$. Thus $\mathcal L(x^\alpha)+x^\alpha$
is bounded above on $(0,\infty)$, and the localization argument in
Lemma~\ref{lem:moment-bounds} gives the claim. For $\beta=1/2$, the uniform
bound holds for $\alpha>-2a/\sigma^2$ \cite[Prop.~3(2)]{benalaya2013},
precisely the range of finite moments of the invariant Gamma distribution.
\end{remark}

The positive moment bounds in Lemma~\ref{lem:moment-bounds} also give uniform bounds for time averages and normalized stochastic integrals of powers of $r_t$.

\begin{corollary}\label{cor:basic-integral-moments}
For every $\alpha\ge0$ and $p>0$,
\begin{equation}\label{eq:basic-integral-moments}
\begin{gathered}
\sup_{T>0}\EE m_\alpha(T)^p
<\infty,\\
\sup_{T>0}\EE\left|
\frac1{\sqrt T}\int_0^T r_t^\alpha\,dW_t
\right|^p<\infty.
\end{gathered}
\end{equation}
\end{corollary}

\begin{proof}
As in the proof of Lemma~\ref{lem:moment-bounds}, it suffices to consider
$p\ge2$, since both bounds for $0<p<2$ follow from the case $p=2$
by Lyapunov's inequality.
For the first bound, Jensen's inequality and Lemma~\ref{lem:moment-bounds} give
\[
\EE m_\alpha(T)^p
\le\frac1T\int_0^T\EE r_t^{\alpha p}\,dt
\le\sup_{t\ge0}\EE r_t^{\alpha p}<\infty.
\]
For the second bound, the Burkholder--Davis--Gundy
and Jensen inequalities yield
\[
\EE\left|\frac1{\sqrt T}\int_0^T r_t^\alpha\,dW_t\right|^p
\le C_p\EE\left(\frac1T\int_0^T r_t^{2\alpha}\,dt\right)^{p/2}
\le\frac{C_p}{T}\int_0^T\EE r_t^{\alpha p}\,dt
\le C_p\sup_{t\ge0}\EE r_t^{\alpha p}<\infty.
\qedhere
\]
\end{proof}

\subsection{Representation for the numerators of the normalized errors}\label{subsec:proof-numerators}

By \eqref{eq:estimators}, the normalized estimation errors satisfy
\[
\sqrt{T}\left(\tilde a_T - a\right)
= \frac{N_1(T)}{D_T},
\qquad
\sqrt{T}\left(\tilde b_T - b \right)
= \frac{N_2(T)}{D_T},
\]
where the denominator $D_T$ is defined in \eqref{eq:DT-definition} and the numerators are given by
\begin{align}
N_1(T) &= \sqrt T\bigl[\sigma^2(1-\beta)m_1(T)^2-aD_T\bigr],\label{eq:N1-definition}
\\
N_2(T) &= \sqrt T\bigl[\sigma^2(1-\beta)m_1(T)-bD_T\bigr].\label{eq:N2-definition}
\end{align}

Our goal is to express the numerators $N_1(T)$ and $N_2(T)$ in terms of the stochastic integrals
$\int_0^T r_t^\beta\,dW_t$ and $\int_0^T r_t^{2-\beta}\,dW_t$.
To this end, we first establish the following auxiliary result.

\Needspace{8\baselineskip}
\begin{lemma}\label{lem:aux-stoch}
For every $T>0$, the following identities hold.
\begin{enumerate}[(i)]
\item
\begin{equation}\label{eq:m1-identity}
U_T:=\sqrt T\left(m_1(T)-\frac ab\right)
=
\frac{\sigma}{b\sqrt T}\int_0^T r_t^\beta\,dW_t
+ \rho_1(T),
\end{equation}
where
\begin{equation}\label{eq:rho_1}
\rho_1(T) = \frac{r_0-r_T}{bT^{1/2}}.
\end{equation}

\item
\begin{equation}\label{eq:moment-identity}
\begin{aligned}
V_T&:=\sqrt T\left[\sigma^2(1-\beta)m_1(T)
+a m_{2-2\beta}(T)-b m_{3-2\beta}(T)\right]\\
&= - \sigma T^{-1/2} \int_0^T r_t^{2-\beta}\,dW_t
+ \rho_2(T),
\end{aligned}
\end{equation}
where
\begin{equation}\label{eq:rho_2}
\rho_2(T) = \frac{r_T^{3-2\beta}-r_0^{3-2\beta}}{(3-2\beta)T^{1/2}}.
\end{equation}
\end{enumerate}

Moreover, for every $p\ge1$, there exists a constant
$C_p>0$ such that
\[
\EE|\rho_i(T)|^p\le C_pT^{-p/2},
\qquad T>0,\quad i=1,2.
\]
In particular, $\rho_i(T)\Lpto0$ as $T\to\infty$
for every $p\ge1$.
\end{lemma}

\begin{proof}
Integrating \eqref{eq:ckls-sde} and dividing by $T$ gives
\[
m_1(T)=\frac ab+\frac{\sigma}{bT}\int_0^T r_t^\beta\,dW_t
+\frac{r_0-r_T}{bT},
\]
which proves \eqref{eq:m1-identity}.
For the second identity, It\^o's formula applied to $f(x)=x^{3-2\beta}$ gives
\begin{align*}
r_T^{3-2\beta}-r_0^{3-2\beta}
&=(3-2\beta)\int_0^T
\left[r_t^{2-2\beta}(a-br_t)+(1-\beta)\sigma^2r_t\right]\,dt
+(3-2\beta)\sigma\int_0^T r_t^{2-\beta}\,dW_t.
\end{align*}
Dividing by $(3-2\beta)\sqrt T$, using the notation $m_\alpha(T)$
and the definition of $\rho_2(T)$ in \eqref{eq:rho_2}, and rearranging
yields \eqref{eq:moment-identity}.

Finally, the definitions of $\rho_1$ and $\rho_2$ imply, for $p\ge1$,
\[
\EE|\rho_1(T)|^p+\EE|\rho_2(T)|^p
\le C_pT^{-p/2}
\bigl(r_0^p+\EE r_T^p
+r_0^{p(3-2\beta)}+\EE r_T^{p(3-2\beta)}\bigr)
\le C_pT^{-p/2},
\]
by Lemma~\ref{lem:moment-bounds}.
\end{proof}

We now use the two identities in Lemma~\ref{lem:aux-stoch} to express $N_1(T)$ and $N_2(T)$ in terms of stochastic integrals and remainders.

\begin{lemma}\label{lem:N12}
For any $T>0$,
\begin{equation}\label{eq:N1}
N_1(T)
=
\sigma m_{3-2\beta}(T) T^{-1/2} \int_0^T r_t^\beta \,dW_t
- \sigma m_1(T) T^{-1/2} \int_0^T r_t^{2-\beta} \,dW_t
+ R_1(T),
\end{equation}
and
\begin{equation}\label{eq:N2}
N_2(T)
=
\sigma m_{2-2\beta}(T) T^{-1/2} \int_0^T r_t^{\beta}\,dW_t
- \sigma T^{-1/2}\int_0^T r_t^{2-\beta}\,dW_t
+ R_2(T),
\end{equation}
where, for every $p\ge1$, there exists a constant
$C_p>0$ such that
\[
\EE|R_k(T)|^p\le C_pT^{-p/2},
\qquad T>0,\quad k=1,2.
\]
In particular,
$R_k(T)\Lpto0$ as $T\to\infty$, $k=1,2$,
for every $p\ge1$.
\end{lemma}

\begin{proof}
The definitions of the numerators in \eqref{eq:N1-definition} and \eqref{eq:N2-definition} give
\[
\begin{aligned}
N_1(T)&=b m_{3-2\beta}(T)U_T+m_1(T)V_T,\\
N_2(T)&=b m_{2-2\beta}(T)U_T+V_T.
\end{aligned}
\]
Substituting \eqref{eq:m1-identity} and \eqref{eq:moment-identity}, we obtain \eqref{eq:N1} and
\eqref{eq:N2}, with
\[
R_1(T)
=
b m_{3-2\beta}(T)\rho_1(T)
+m_1(T)\rho_2(T),
\]
and
\[
R_2(T)
=
b m_{2-2\beta}(T)\rho_1(T)
+\rho_2(T).
\]

It remains to bound the remainders.
The empirical moments $m_1(T)$, $m_{2-2\beta}(T)$, and $m_{3-2\beta}(T)$
have uniformly bounded moments
by \eqref{eq:basic-integral-moments}.
Moreover, Lemma~\ref{lem:aux-stoch} implies that
\[
\EE|\rho_i(T)|^{2p}\le C_pT^{-p},
\qquad i=1,2.
\]
Hence, by the Cauchy--Schwarz inequality,
\begin{align*}
\EE\left|
m_\alpha(T)\rho_i(T)
\right|^p
&\le
\left[
\EE m_\alpha(T)^{2p}
\right]^{1/2}
\left[\EE|\rho_i(T)|^{2p}\right]^{1/2}
\le C_pT^{-p/2},
\end{align*}
for $\alpha\in\{1,2-2\beta,3-2\beta\}$
and $i=1,2$.

Combining these bounds with the expressions
for $R_1(T)$ and $R_2(T)$, we conclude that
\[
\EE|R_k(T)|^p\le C_pT^{-p/2},
\qquad k=1,2,
\]
which completes the proof.
\end{proof}

\subsection{Proof of asymptotic normality}\label{subsec:proof-normality}

We first establish a joint central limit theorem for the
normalized stochastic integrals appearing in Lemma~\ref{lem:N12}.

\begin{lemma}\label{lem:mart-clt}
As $T\to\infty$,
\[
Z_T := 
\frac{1}{\sqrt T}
\begin{pmatrix}
\int_0^T r_t^\beta\,dW_t \\[1ex]
-\int_0^T r_t^{2-\beta}\,dW_t
\end{pmatrix}
\dto
\ND(\vect0,\Gamma),
\]
where $\Gamma$ is given by \eqref{eq:Gamma}.
\end{lemma}

\begin{proof}
Let $M_T=\sqrt T\,Z_T$ for $T>0$ and $M_0=\vect0$.
By Lemma~\ref{lem:moment-bounds}, $M$ is a square-integrable continuous
martingale on every finite interval.
Its quadratic variation matrix is
\[
\langle M\rangle_T
= \begin{pmatrix}
\int_0^T r_t^{2\beta}\,dt
& -\int_0^T r_t^2\,dt
\\[2ex]
-\int_0^T r_t^2\,dt
& \int_0^T r_t^{4-2\beta}\,dt
\end{pmatrix}
=T\widehat\Gamma_T,
\]
where $\widehat\Gamma_T$ is defined in \eqref{eq:empirical-covariance-components}.
By the ergodic convergence \eqref{eq:ergodic-mu}, applied with
$\alpha=2\beta$, $\alpha=2$ and $\alpha=4-2\beta$, we obtain
\[
\frac{1}{T}\langle M\rangle_T=\widehat\Gamma_T
\to
\Gamma
\qquad \text{a.s. as } T\to\infty.
\]
Applying the central limit theorem for continuous local
martingales \cite{vanZanten2000} gives
\[
Z_T = \frac{1}{\sqrt T}M_T
\dto
\ND (\vect0,\Gamma)\qquad\text{as }T\to\infty.
\]
This proves the lemma.
\end{proof}

\begin{proof}[Proof of Theorem~\ref{thm:asymptotic-normality}]
By Lemma~\ref{lem:N12},
\begin{equation}\label{eq:estimator-vector-representation}
\sqrt{T}
\begin{pmatrix}
\tilde a_T-a\\[2pt]
\tilde b_T-b
\end{pmatrix}
= \frac{\sigma}{D_T}\widehat{A}_T Z_T+\frac{1}{D_T}R_T,
\end{equation}
where $\widehat{A}_T$ is defined by
\eqref{eq:empirical-covariance-components},
$Z_T$ is defined in Lemma~\ref{lem:mart-clt}, and
\[
R_T:=
\begin{pmatrix}
R_1(T)\\ R_2(T)
\end{pmatrix}.
\]

By \eqref{eq:ergodic-mu} and \eqref{eq:DT-limit},
$\widehat{A}_T\to A$ and $D_T\to D>0$ almost surely as $T\to\infty$.
Lemma~\ref{lem:N12} gives $R_T\to\vect0$ in probability,
and Lemma~\ref{lem:mart-clt} gives
$Z_T\dto\ND(\vect0,\Gamma)$ as $T\to\infty$.
Slutsky's theorem applied to \eqref{eq:estimator-vector-representation}
therefore yields the asserted normal limit with covariance
\[
\frac{\sigma^2}{D^2}A\Gamma A^\top
=\frac{b^4}{a^2\sigma^2(1-\beta)^2}A\Gamma A^\top
=\Sigma.
\]

It remains to verify positive definiteness.
The Cauchy--Schwarz inequality applied to $x^\beta$ and $x^{2-\beta}$
with respect to $p_\infty(x)\,dx$ gives
\[
\det\Gamma
=\mu_{2\beta}\mu_{4-2\beta}-\mu_2^2\ge0.
\]
Equality would require the ratio $x^{2-\beta}/x^\beta=x^{2-2\beta}$
to be constant $p_\infty(x)\,dx$-almost everywhere. Since $\beta<1$,
this ratio is strictly increasing on $(0,\infty)$, where $p_\infty$ is positive.
Hence $\det\Gamma>0$ and $\Gamma$ is positive definite.
Moreover, \eqref{eq:stationary-identities} implies
\[
\det A
=\mu_{3-2\beta}-\frac ab\mu_{2-2\beta}
=D>0.
\]
Therefore $\Sigma=(\sigma^2/D^2)A\Gamma A^\top$ is positive
definite. This completes the proof.
\end{proof}

\subsection{Moment bounds for the denominator $D_T$}\label{subsec:proof-denominator}

We begin by establishing an $L^p$-convergence rate
for the denominator $D_T$.

\begin{lemma}\label{lem:D-rate}
For every $p>0$, there exists a constant
$C_p>0$ such that
\[
\EE|D_T-D|^p\le C_pT^{-p/2},
\qquad T\ge1,
\]
where $D$ is defined in \eqref{eq:DT-limit}.
\end{lemma}

\begin{proof}
As in the proof of Lemma~\ref{lem:moment-bounds}, it suffices to consider
$p\ge1$, by Lyapunov's inequality applied to $\sqrt T(D_T-D)$.
By the definitions of $U_T$ and $N_2(T)$ and the identity
$bD=\sigma^2(1-\beta)a/b$,
\begin{equation}\label{eq:denominator-fluctuation}
b\sqrt T(D_T-D)=\sigma^2(1-\beta)U_T-N_2(T).
\end{equation}
Lemma~\ref{lem:aux-stoch} and Corollary~\ref{cor:basic-integral-moments}
give $\sup_{T\ge1}\EE|U_T|^p<\infty$.
Likewise, in \eqref{eq:N2}, the empirical moment and the normalized stochastic
integrals have uniformly bounded moments of order $2p$ by
Corollary~\ref{cor:basic-integral-moments}. H\"older's inequality and the
remainder bound in Lemma~\ref{lem:N12} therefore give
$\sup_{T\ge1}\EE|N_2(T)|^p<\infty$. The claim now follows from \eqref{eq:denominator-fluctuation}.
\end{proof}

Lemma~\ref{lem:D-rate} controls deviations of $D_T$ from its positive limit. To bound the moments of the estimation errors, we also need to control the reciprocal of $D_T$ when the denominator is small.

\begin{lemma}\label{lem:D-inverse}
For every $p>0$,
\begin{equation}\label{eq:fixed-horizon-inverse-moments}
\EE D_T^{-p}<\infty,\qquad T>0.
\end{equation}
Moreover,
\[
\sup_{T\ge1}\EE D_T^{-p}<\infty.
\]
\end{lemma}

\begin{proof}
As in the proof of Lemma~\ref{lem:moment-bounds}, it suffices to consider
$p\ge1$. Indeed, for $0<p<1$, Lyapunov's inequality gives
$\EE D_T^{-p}\le(\EE D_T^{-1})^p$ for every $T>0$.
For a continuous function $z$ on $[0,h]$, write
\begin{equation}\label{eq:Qh-definition}
\overline z_h=\frac1h\int_0^h z_t\,dt,\qquad
Q_h(z)=\frac1h\int_0^h(z_t-\overline z_h)^2\,dt
=\frac1{2h^2}\int_0^h\int_0^h(z_t-z_s)^2\,ds\,dt.
\end{equation}
\smallskip\noindent\emph{Step 1: Inverse moments of $Q_h(W)$.}
By Shi and Yor \cite[p.~103, Eq.~(3)]{shiYor1997},
\[
\EE e^{-sQ_1(W)}=\left(\frac{\sqrt{2s}}{\sinh\sqrt{2s}}\right)^{1/2},
\qquad s>0.
\]
For $x,m>0$, the gamma integral gives
\[
x^{-m}=\frac{1}{\Gamma(m)}\int_0^\infty s^{m-1}e^{-sx}\,ds.
\]
Since $Q_1(W)>0$ almost surely, Tonelli's theorem and the preceding
Laplace transform yield
\[
\EE Q_1(W)^{-m}
=\frac{1}{\Gamma(m)}\int_0^\infty
s^{m-1}\left(\frac{\sqrt{2s}}{\sinh\sqrt{2s}}\right)^{1/2}\,ds<\infty.
\]
Indeed, $\sinh y\sim y$ as $y\downarrow0$, so the last integrand is
asymptotic to $s^{m-1}$ at zero. At infinity, $\sinh y\sim e^y/2$
gives an integrable bound of order $s^{m-3/4}e^{-\sqrt{s/2}}$.
For $h>0$, Brownian scaling gives $\{h^{-1/2}W_{ht},\,0\le t\le1\}$
the same law as $\{W_t,\,0\le t\le1\}$. Thus $Q_h(W)/h\stackrel{d}{=}Q_1(W)$, and
\begin{equation}\label{eq:brownian-variance-inverse}
\EE Q_h(W)^{-m}=h^{-m}\EE Q_1(W)^{-m}<\infty,\qquad h>0,\quad m>0.
\end{equation}

\smallskip\noindent\emph{Step 2: inverse moments at a fixed horizon.}
Fix $T>0$ and $0<h\le\min\{1,T\}$. To cover also the case in which the CIR process can reach zero,
we work up to the first exit time from a neighborhood of $r_0$ bounded away
from zero. Set
\[
\ell=\frac{r_0}{2},\qquad u=\frac{3r_0}{2},\qquad
\tau=\inf\{t\ge0:r_t\notin(\ell,u)\}.
\]
The drift and diffusion coefficients are bounded on $[\ell,u]$.
Consequently, the stopped SDE and the
Burkholder--Davis--Gundy inequality imply, for every integer $m\ge1$,
\[
\EE\sup_{0\le t\le h}|r_{t\wedge\tau}-r_0|^{2m}
\le C_m(h^{2m}+h^m)\le C_mh^m,\qquad 0<h\le1.
\]
On $\{\tau\le h\}$, continuity gives
$|r_\tau-r_0|=r_0/2$. Markov's inequality therefore yields
\begin{equation}\label{eq:initial-exit-bound}
\prob(\tau\le h)\le C_mh^m,\qquad 0<h\le1.
\end{equation}

Consider the Lamperti transformation
\[
Y_t=\frac{r_t^{1-\beta}}{\sigma(1-\beta)}.
\]
It\^o's formula, applied up to $\tau$, gives
\begin{equation}\label{eq:stopped-lamperti}
Y_t=Y_0+W_t+A_t,\qquad
A_t=\int_0^t g(r_s)\,ds,\qquad 0\le t\le\tau,
\end{equation}
where
\[
g(x)=\frac a\sigma x^{-\beta}
-\frac b\sigma x^{1-\beta}
-\frac{\beta\sigma}{2}x^{\beta-1}.
\]
Let $K=\sup_{\ell\le x\le u}|g(x)|<\infty$.
On $\{\tau>h\}$, it follows that
\begin{equation}\label{eq:lamperti-drift-bound}
\sup_{0\le t\le h}|A_t|\le Kh.
\end{equation}

On $\{\tau>h\}$, fix $s,t\in[0,h]$ with $Y_t\ne Y_s$.
Applying the mean value theorem to the Lamperti map between $r_s$ and $r_t$
gives, for some $\xi$ between these two values,
\[
\frac{r_t-r_s}{Y_t-Y_s}=\sigma\xi^\beta\ge\sigma\ell^\beta.
\]
Since $r_v^{2-2\beta}=\sigma^2(1-\beta)^2Y_v^2$ and
$Y_v\ge\ell^{1-\beta}/(\sigma(1-\beta))$ for $v\in[0,h]$, we also have
\[
\frac{r_t^{2-2\beta}-r_s^{2-2\beta}}{Y_t-Y_s}
=\sigma^2(1-\beta)^2(Y_t+Y_s)
\ge 2(1-\beta)\sigma\ell^{1-\beta}.
\]
Taking the product and multiplying by $(Y_t-Y_s)^2$ gives
\[
(r_t-r_s)(r_t^{2-2\beta}-r_s^{2-2\beta})
\ge c_0(Y_t-Y_s)^2,
\]
where $c_0=2(1-\beta)\sigma^2\ell>0$. If $Y_t=Y_s$, both sides vanish.
The integrand in \eqref{eq:D-double-integral} is
nonnegative, so restricting the integration to $[0,h]^2$ gives
\[
D_T\ge\frac{1}{2T^2}\int_0^h\int_0^h
(r_t-r_s)(r_t^{2-2\beta}-r_s^{2-2\beta})\,ds\,dt
=\frac{h^2}{T^2}D_h.
\]
On $\{\tau>h\}$, the pointwise bound above holds throughout $[0,h]^2$.
Integrating it over this square and dividing by $2h^2$ gives
$D_h\ge c_0 Q_h(Y)$ by the definition of $Q_h$ in \eqref{eq:Qh-definition}. Consequently,
\begin{equation}\label{eq:D-local-variance}
D_T\ge\frac{h^2}{T^2}D_h
\ge c_0\frac{h^2}{T^2}Q_h(Y)
\qquad\text{on }\{\tau>h\}.
\end{equation}
On the same event, centering \eqref{eq:stopped-lamperti} over $[0,h]$
and using $(x-y)^2\le 2x^2+2y^2$ gives the first inequality below.
For the second, \eqref{eq:Qh-definition} and \eqref{eq:lamperti-drift-bound}
give $Q_h(A)\le h^{-1}\int_0^h A_t^2\,dt\le K^2h^2$. Thus
\[
Q_h(W)\le2Q_h(Y)+2Q_h(A)
\le2Q_h(Y)+2K^2h^2.
\]
Together with \eqref{eq:D-local-variance}, this gives, for any $\varepsilon>0$,
\[
\{D_T\le\varepsilon,\ \tau>h\}
\subseteq
\left\{Q_h(W)
\le\frac{2T^2\varepsilon}{c_0h^2}+2K^2h^2\right\}.
\]
Splitting according to whether $\tau\le h$ and using this inclusion gives,
for $0<h\le\min\{1,T\}$ and every integer $m\ge1$,
\[
\begin{aligned}
\prob(D_T\le\varepsilon)
&\le \prob(\tau\le h)+
\prob\!\left(Q_h(W)\le
\frac{2T^2\varepsilon}{c_0h^2}+2K^2h^2\right)\\
&\le C_mh^m+
\left(\frac{2T^2\varepsilon}{c_0h^2}+2K^2h^2\right)^m
\EE Q_h(W)^{-m}\\
&\le C_mh^m+C_m h^{-m}
\left(\frac{2T^2\varepsilon}{c_0h^2}+2K^2h^2\right)^m.
\end{aligned}
\]
The second line follows from \eqref{eq:initial-exit-bound} and Markov's
inequality applied to $Q_h(W)^{-m}$. The last line uses
$\EE Q_h(W)^{-m}\le C_m h^{-m}$ from \eqref{eq:brownian-variance-inverse}.
To balance $\varepsilon/h^2$ and $h^2$, take $h=\varepsilon^{1/4}$. For sufficiently small
$\varepsilon>0$, we have $h\le\min\{1,T\}$, and hence
\begin{equation}\label{eq:D-small-ball}
\prob(D_T\le\varepsilon)
\le C_{m,T}\varepsilon^{m/4}
\qquad\text{for every integer }m\ge1.
\end{equation}
For any $p\ge1$, choosing an integer $m>4p$ in this bound shows that
\[
\EE D_T^{-p}
=p\int_0^\infty\varepsilon^{-p-1}
\prob(D_T<\varepsilon)\,d\varepsilon<\infty.
\]
This proves the fixed-horizon assertion \eqref{eq:fixed-horizon-inverse-moments}.

\smallskip\noindent\emph{Step 3: uniformity over $T\ge1$.}
Fix $p\ge1$ and $T\ge1$. On $\{D_T\ge D/2\}$, we have $D_T^{-p}\le(2/D)^p$. Splitting the
expectation and applying the Cauchy--Schwarz inequality to the second term gives
\begin{equation}\label{eq:D-inverse-split}
\begin{aligned}
\EE D_T^{-p}
&=\EE\!\left[D_T^{-p}\mathbf{1}_{\{D_T\ge D/2\}}\right]
 +\EE\!\left[D_T^{-p}\mathbf{1}_{\{D_T<D/2\}}\right]\\
&\le \left(\frac2D\right)^p
 +(\EE D_T^{-2p})^{1/2}\prob(D_T<D/2)^{1/2}.
\end{aligned}
\end{equation}

To bound the first factor in the product, observe that $T^2D_T$ is
nondecreasing because the integrand in \eqref{eq:D-double-integral}
is nonnegative. Thus $D_T\ge T^{-2}D_1$, which gives
\begin{equation}\label{eq:D-inverse-growth}
(\EE D_T^{-2p})^{1/2}\le T^{2p}(\EE D_1^{-2p})^{1/2}\le C_p T^{2p},
\end{equation}
where $C_p=(\EE D_1^{-2p})^{1/2}<\infty$ by
\eqref{eq:fixed-horizon-inverse-moments} with $T=1$ and order $2p$.
For every $q\ge1$, Markov's inequality
and Lemma~\ref{lem:D-rate} give
\begin{equation}\label{eq:D-lower-tail}
\prob(D_T<D/2)
\le
\left(\frac2D\right)^q
\EE|D_T-D|^q
\le C_qT^{-q/2}.
\end{equation}
Substituting \eqref{eq:D-inverse-growth} and \eqref{eq:D-lower-tail}
into \eqref{eq:D-inverse-split}, we obtain
\[
\EE D_T^{-p}
\le
\left(\frac2D\right)^p
+C_{p,q}T^{2p-q/4}.
\]
Choosing $q>8p$, we conclude that
\[
\sup_{T\ge1}\EE D_T^{-p}<\infty,
\]
which completes the proof.
\end{proof}

\subsection{Proof of Theorem~\ref{thm:Lp-convergence}}\label{subsec:proof-lp}

By \eqref{eq:estimators}, each estimator is a constant multiple of a power
of $m_1(T)$ times $D_T^{-1}$. Corollary~\ref{cor:basic-integral-moments},
Lemma~\ref{lem:D-inverse}, and H\"older's inequality therefore give finite
absolute moments of every positive order for each $T>0$.

We now establish the convergence rate. As in the proof of Lemma~\ref{lem:D-rate},
it suffices to consider $p\ge1$, by Lyapunov's inequality applied to
$\sqrt T(\tilde a_T-a)$ and $\sqrt T(\tilde b_T-b)$.
Combining \eqref{eq:basic-integral-moments} with the
representations \eqref{eq:N1} and \eqref{eq:N2}, and using
H\"older's inequality and the remainder bounds in
Lemma~\ref{lem:N12}, we obtain
\[
\sup_{T\ge1}\EE|N_k(T)|^p<\infty,
\qquad k=1,2,
\]
for every $p\ge1$.

Recall that
\[
\sqrt T(\tilde a_T-a)=\frac{N_1(T)}{D_T},
\qquad
\sqrt T(\tilde b_T-b)=\frac{N_2(T)}{D_T}.
\]
By the Cauchy--Schwarz inequality and
Lemma~\ref{lem:D-inverse},
\[
\begin{aligned}
\EE\left|\frac{N_k(T)}{D_T}\right|^p
&\le
\bigl(\EE|N_k(T)|^{2p}\bigr)^{1/2}
\bigl(\EE D_T^{-2p}\bigr)^{1/2}\\
&\le C_p,
\qquad T\ge1,\quad k=1,2.
\end{aligned}
\]
Consequently,
\[
\EE|\tilde a_T-a|^p
+\EE|\tilde b_T-b|^p
\le C_pT^{-p/2},
\qquad T\ge1,
\]
for every $p\ge1$.

This completes the proof.
\qed

\subsection{Proofs of the corollaries}\label{subsec:proof-corollaries}

\begin{proof}[Proof of Corollary~\ref{cor:moment-convergence}]
Set $\Delta_T=\sqrt T(\tilde\theta_T-\theta)$.
By Theorem~\ref{thm:asymptotic-normality},
$\Delta_T\dto Z$ as $T\to\infty$. Moreover, Theorem~\ref{thm:Lp-convergence}
implies that
\[
\sup_{T\ge1}\EE\|\Delta_T\|^s<\infty
\qquad\text{for every }s>0,
\]
where $\|\cdot\|$ denotes the Euclidean norm.
Fix $p>0$ and choose $s>p$. This bound implies uniform
integrability of both $\{|\Delta_{T,1}|^p:T\ge1\}$
and $\{|\Delta_{T,2}|^p:T\ge1\}$. Hence, as $T\to\infty$, convergence in distribution yields
\[
\begin{aligned}
T^{p/2}\EE|\tilde a_T-a|^p&\to\EE|Z_1|^p,\\
T^{p/2}\EE|\tilde b_T-b|^p&\to\EE|Z_2|^p.
\end{aligned}
\]
The limits are finite and positive because $\Sigma$ is positive
definite. This proves \eqref{eq:normalized-moment-limit}.

Taking $s>2$ similarly gives convergence of the first moments
and all entries of the second-moment matrix as $T\to\infty$,
\[
\EE\Delta_T\to\vect0,
\qquad
\EE[\Delta_T\Delta_T^\top]\to\Sigma.
\]
Consequently,
\[
T\operatorname{Cov}(\tilde\theta_T)
=\EE[\Delta_T\Delta_T^\top]
-(\EE\Delta_T)(\EE\Delta_T)^\top
\to\Sigma,
\]
which proves \eqref{eq:bias-covariance-limits}.
\end{proof}

\begin{proof}[Proof of Corollary~\ref{cor:studentization}]
Work on the event of probability one described in
Remark~\ref{rem:positive-denominator}. For every $T>0$, there
exists $h\in(0,T]$ such that the trajectory is strictly
positive and nonconstant on $[0,h]$.
For every $T>0$ and $u=(u_1,u_2)^\top\in\R^2$,
\[
u^\top\widehat\Gamma_Tu
=\frac1T\int_0^T
\bigl(u_1r_t^\beta-u_2r_t^{2-\beta}\bigr)^2\,dt.
\]
If this integral vanishes, continuity implies
$u_1r_t^\beta=u_2r_t^{2-\beta}$ for all $t\in[0,T]$.
If $u_2=0$, positivity on $[0,h]$ gives $u_1=0$; otherwise,
$r_t^{2-2\beta}=u_1/u_2$ for all $t\in[0,h]$, contradicting
nonconstancy on that interval. Hence $\widehat\Gamma_T$
is positive definite.
Also, $\det \widehat{A}_T=D_T>0$, so \eqref{eq:Sigma-hat} shows that
$\widehat\Sigma_T$ is positive definite for every $T>0$.

By \eqref{eq:ergodic-mu} and \eqref{eq:DT-limit},
\[
\widehat{A}_T\to A,
\qquad
\widehat\Gamma_T\to\Gamma,
\qquad
D_T\to D>0
\qquad\text{a.s. as }T\to\infty.
\]
Thus $\widehat\Sigma_T\to\Sigma$ almost surely.
The inverse square root is continuous on the set of positive
definite matrices, so
$\widehat\Sigma_T^{-1/2}\to\Sigma^{-1/2}$ almost surely.
Combining this with Theorem~\ref{thm:asymptotic-normality}
and Slutsky's theorem proves \eqref{eq:studentized-limit}.
Taking squared Euclidean norms gives \eqref{eq:wald-limit}.
\end{proof}

\end{document}